\documentclass[10pt]{article}
\usepackage{graphicx}
\usepackage[utf8]{inputenc}
\usepackage{amsmath}
\usepackage{combelow}
\usepackage[pdftex,pdfpagelabels,hypertexnames=false]{hyperref}
\usepackage{combelow}
\usepackage{amssymb}
\usepackage{amsthm}
\usepackage{enumerate}
\usepackage{fullpage}
\usepackage{url}
\usepackage{float}
\usepackage{verbatim}
\usepackage{xcolor}
\usepackage{afterpage}
\usepackage{titlesec}

\allowdisplaybreaks   

\usepackage[style=numeric, giveninits=true, maxnames=4]{biblatex}
\theoremstyle{plain}
\newtheorem{thm}{Theorem}[section]
\newtheorem{defi}[thm]{Definition}
\newtheorem{lem}[thm]{Lemma}

\newtheorem{prop}[thm]{Proposition}

\newcommand{\R}{\mathbb{R}}
\newcommand{\N}{\mathbb{N}}

\DeclareMathOperator{\trace}{tr}

\newenvironment{rcases}
  {\left.\begin{aligned}}
  {\end{aligned}\right\rbrace}

\title{Long-time analysis of stochastic inertial primal-dual dynamics with vanishing damping}

\author{Radu Ioan Bo\cb{t} \footnote{Faculty of Mathematics, University of Vienna, Oskar-Morgenstern-Platz 1, 1090 Vienna, Austria, e-mail: \url{radu.bot@univie.ac.at}.}  \and Chiara Schindler \footnote{Faculty of Mathematics, University of Vienna, Oskar-Morgenstern-Platz 1, 1090 Vienna, Austria, e-mail: \url{chiara.schindler@univie.ac.at}.}}

\date{}

\begin{document}

\maketitle

\begin{abstract}
We study stochastic inertial primal–dual dynamics with vanishing damping for minimizing a convex function with Lipschitz continuous gradient subject to linear equality constraints in separable Hilbert spaces.  We establish existence and uniqueness of a global strong solution under suitable assumptions.  Under $t^2$-weighted square-integrability of the diffusion coefficients, a Lyapunov analysis yields an $\mathcal{O}\left(\frac{1}{t^2}\right)$ rate for the augmented Lagrangian gap,  the objective error and the feasibility residual and an $\mathcal{O}\left(\frac{1}{t}\right)$ rate for the primal-dual velocity and the dual residual,  both almost surely and in expectation.  We also prove almost-sure weak convergence of the trajectory to a primal-dual optimal solution.
\end{abstract}

\vspace{1ex}


\section{Introduction}

Consider the constrained optimization problem
\begin{align}\label{eq:constrained-optimization-problem}
\begin{split}
    \min \ & f(x),
    \\ \mbox{such that} \ & Ax = b
\end{split}
\end{align}
where we make the following assumptions:
\begin{align}\label{eq:setting}
    \begin{cases}
        \mathcal{X},  \mathcal{Y} \ \mbox{are separable real Hilbert spaces},
        \\ f: \mathcal{X}\rightarrow\mathbb{R} \ \mbox{is a convex and differentiable function with a $L_{\nabla f}$-Lipschitz continuous gradient} \ (L_{\nabla f} >0),
        \\ A:\mathcal{X}\rightarrow\mathcal{Y} \ \mbox{is a linear and continuous operator and} \ b\in\mathcal{Y},
        \\ \mbox{the set} \ \mathbb{S} \ \mbox{of primal-dual optimal solutions of~\eqref{eq:constrained-optimization-problem} is nonempty and} \ f_*:=\inf\{f(x) : Ax = b\} \in \R.
    \end{cases}
\end{align}
Linear equality-constrained formulations arise in a wide field of applications, including image recovery~\cite{goldstein-odonoghue-setzer-baraniuk}, machine learning~\cite{boyd-parikh-chu-peleato-eckstein, lin-li-fang}, the optimization of load sharing in power grids~\cite{yi-hong-liu, yi-hong-liu-2016}, distributed optimization~\cite{zeng-yi-hong-xie} and network optimization~\cite{shi-johansson,zeng-lei-chen}.

For unconstrained optimization problems involving the minimization of a function $f$ over a real Hilbert space ${\cal X}$, where only noisy observations of the gradient are available, a basic stochastic dynamical model is the gradient flow
\begin{align*}
    \begin{cases}
        dX(t) = -\nabla f(X(t))dt + \sigma_X(t)dW_X(t),
        \\ X(t_0) = X_0.
    \end{cases}
\end{align*}
The system is defined on a filtered probability space $(\Omega,\mathcal{F},\{\mathcal{F}_t\}_{t\geq t_0}, \mathbb{P})$, where $t_0 \geq 0$,  $W_X$ denotes a cylindrical Brownian motion and $\sigma_X: [t_0,+\infty)\rightarrow \mathcal{L}_2(\mathcal{X},\mathcal{X})$ is a measurable map.  This system was studied by Maulen-Soto, Fadili and Attouch in~\cite{soto-fadili-attouch}.  

As in the deterministic setting, introducing inertia and suitable damping or time-scaling coefficients can lead to improved convergence rates under appropriate assumptions.  Relevant stochastic models include the stochastic heavy-ball system with friction
\begin{align}\label{eq:SHBF}\tag{SHBF}
    \begin{cases}
        dX(t) = Y(t) dt,
        \\ dY(t) = (-\lambda Y(t) - b(t)\nabla f(X(t)))dt + \sigma_X(t)dW_X(t),
        \\ X(t_0) = X_0, \ Y(t_0) = Y_0,
    \end{cases}
\end{align}
where $\lambda > 0$ and $b:[t_0,+\infty)\rightarrow (0,+\infty)$ is continuously differentiable and nondecreasing,  and the Su-Boyd-Cand\`{e}s Asymptotic Vanishing Damping system
\begin{align}\label{eq:SAVD}\tag{SAVD}
    \begin{cases}
        dX(t) = Y(t)dt,
        \\ dY(t) = \left(-\frac{\alpha}{t}Y(t) - \nabla f(X(t))\right)dt + \sigma_X(t) dW_X(t),
        \\ X(t_0) = X_0, \ Y(t_0) = Y_0,
    \end{cases}
\end{align}
with $\alpha > 3$. 

Under the assumptions on the coefficients imposed in~\cite{bot-s-heavy-ball}, the objective error $f(X(t)) - \inf_{\cal X} f$ satisfies convergence rates of $\mathcal{O}\left(\frac{1}{b(t)}\right)$ for \eqref{eq:SHBF} and $\mathcal{O}\left(\frac{1}{t^2}\right)$ for \eqref{eq:SAVD}, respectively,  both almost surely and in expectation.  The deterministic counterparts of these systems were studied in~\cite{attouch-bot-hulett-nguyen--heavy-ball} and~\cite{su-boyd-candes}, respectively. 

The name ``asymptotically vanishing damping'' refers to the damping coefficient $\frac{\alpha}{t}$,  which tends to zero as $t\rightarrow +\infty$.  The deterministic counterpart of \eqref{eq:SAVD} provides a continuous-time model of Nesterov’s accelerated gradient method~\cite{nesterov-acc-gradient, su-boyd-candes}.

For a constrained optimization problem in the deterministic discrete-time setting,  standard approaches include the Augmented Lagrangian Method~\cite{rockafellar} and the Alternating Direction Method of Multipliers~\cite{boyd-parikh-chu-peleato-eckstein}. The primal-dual systems of optimality conditions arising from the constrained minimization problem can be expressed equivalently as monotone inclusion problems~\cite{rockafellar, rockafellar-prox-point-alg}, which means that there exists a close relation of these methods with algorithms for finding zeros of maximally monotone operators.

In the deterministic constrained setting, Bo\c t and Nguyen~\cite{bot-nguyen} studied the dynamical system
\begin{align}\label{eq:deterministic-system}\tag{PD-AVD}
    \begin{cases}
        \ddot{x}(t) + \frac{\alpha}{t}\dot{x}(t) + \nabla_x\mathcal{L}_\beta(x(t),\lambda(t)+\theta t\dot{\lambda}(t)) = 0,
        \\ \ddot{\lambda}(t) + \frac{\alpha}{t}\dot{\lambda}(t) - \nabla_\lambda\mathcal{L}_\beta(x(t)+\theta t\dot{x}(t),\lambda(t)) = 0,
        \\ (x(t_0),\lambda(t_0)) = (x_0,\lambda_0),  \ (\dot{x}(t_0), \dot{\lambda}(t_0)) = (\dot{x}_0,\dot{\lambda}_0),
    \end{cases}
\end{align}
where
\begin{align}\label{eq:parameters}
t_0>0, \qquad \alpha \geq 3,  \qquad \frac{1}{2} \geq \theta \geq \frac{1}{\alpha-1},  \qquad \beta \geq 0,
\end{align}
and $\mathcal{L}_\beta$ denotes the so-called augmented Lagrangian,  related to the classical Lagrangian $\mathcal{L}$ by
\begin{align*}
    \mathcal{L}_\beta(x,\lambda) = \mathcal{L}(x,\lambda) + \frac{\beta}{2}\|Ax-b\|^2 = f(x) + \langle \lambda, Ax-b\rangle + \frac{\beta}{2}\|Ax-b\|^2.
\end{align*}
For every feasible $x\in\mathcal{X}$ and every $\lambda\in\mathcal{Y}$, we have
\begin{align*}
    f(x) = \mathcal{L}_\beta(x,\lambda) = \mathcal{L}(x,\lambda).
\end{align*}
Building on this framework, Hulett and Nguyen~\cite{hulett-nguyen} extended the analysis to a related primal-dual dynamical system incorporating an additional time-dependent scaling function.

We now introduce the stochastic counterpart of~\eqref{eq:deterministic-system},  which is the focus of this paper,
\begin{align}\label{eq:system-with-lagrangian}\tag{S-PD-AVD-$\mathcal{L}_\beta$}
    \begin{cases}
    dX(t) = Y(t)dt,
    \\dY(t) = \left(-\frac{\alpha}{t}Y(t) - \nabla_x \mathcal{L}_\beta(X(t),\Lambda(t) + \theta t \Upsilon(t))\right)dt + \sigma_X(t) dW_X(t),
    \\ d\Lambda(t) = \Upsilon(t)dt,
    \\ d\Upsilon(t) = \left(-\frac{\alpha}{t}\Upsilon(t) + \nabla_\lambda \mathcal{L}_\beta(X(t) + \theta t Y(t), \Lambda(t))\right)dt + \sigma_\Lambda(t)dW_\Lambda(t),
    \\ (X(t_0),\Lambda(t_0),Y(t_0),\Upsilon(t_0)) = (x_0,\lambda_0,\dot{x}_0,\dot{\lambda}_0),
    \end{cases}
\end{align}
where the system parameters are assumed to lie in the regime specified by \eqref{eq:parameters}. The system is defined on a filtered probability space $(\Omega,\mathcal{F},\{\mathcal{F}_t\}_{t\geq t_0}, \mathbb{P})$ where $W_X, W_\Lambda$ are cylindrical Brownian motions on ${\cal X}$ and ${\cal Y}$, respectively, with respect to this filtration. For the asymptotic analyis, the two Brownian motions need not be independent -- this condition is only required to guarantee the existence of a unique strong solution of the system. The diffusion coefficients $\sigma_X: [t_0,+\infty)\rightarrow \mathcal{L}_2(\mathcal{X},\mathcal{X})$ and $\sigma_\Lambda:[t_0,+\infty)\rightarrow \mathcal{L}_2(\mathcal{Y},\mathcal{Y})$ are deterministic measurable maps.

Using the expressions for the partial gradients of $\mathcal{L}_\beta$,  we can equivalently write the system as
\begin{align}\label{eq:system-without-lagrangian}\tag{S-PD-AVD}
    \begin{cases}
    dX(t) = Y(t) dt,
    \\ dY(t) = \left(-\frac{\alpha}{t}Y(t) - \nabla f(X(t)) - A^*(\Lambda(t) + \theta t\Upsilon(t)) - \beta A^*(AX(t)-b)\right)dt + \sigma_X(t)dW_X(t),
    \\ d\Lambda(t) = \Upsilon(t)dt,
    \\ d\Upsilon(t) = \left(-\frac{\alpha}{t}\Upsilon(t) + A(X(t) + \theta tY(t)) - b\right)dt + \sigma_\Lambda(t)dW_\Lambda(t),
    \\ (X(t_0),\Lambda(t_0),Y(t_0),\Upsilon(t_0)) = (x_0,\lambda_0,\dot{x}_0,\dot{\lambda}_0).
    \end{cases}
\end{align}
For this system, we first establish existence and uniqueness of a global strong solution under uniform boundedness of the diffusion coefficients.  

For the long-time analysis, we assume that the maps $t\mapsto t\|\sigma_X(t)\|_{\mathrm{HS}}$ and $t\mapsto t\|\sigma_\Lambda(t)\|_{HS}$ are square-integrable,  where $\|\cdot\|_{HS}$ denotes the Hilbert-Schmidt norm.  Using a Lyapunov analysis, we show that the augmented Lagrangian gap $\mathcal{L}_\beta(X(t),\lambda_*) - \mathcal{L}_\beta(x_*,\Lambda(t))$,   the objective error $|f(X(t)) - f_*|$, and the feasibility residual $\|A(X(t)) - b\|$ converge with rates of $\mathcal{O}\left(\frac{1}{t^2}\right)$ as $t \to +\infty$, both almost surely and in expectation.  We also show that,  $(x_*, \lambda_*) \in \mathbb{S}$,  the primal-dual velocity $\|(Y(t),\Upsilon(t))\|$ and the dual residual  $\|A^*(\Lambda(t)-\lambda_*)\|$ convergence with rates of $\mathcal{O}\left(\frac{1}{t}\right)$ as $t \to +\infty$, both almost surely and in expectation. 

We also prove that, almost surely, the primal–dual trajectory $(X(t), \Lambda(t))$ converges weakly to a possibly random primal–dual optimal solution of~\eqref{eq:constrained-optimization-problem}.  Our results extend the deterministic analysis of~\cite{bot-nguyen} to the stochastic setting and cover the full range $\alpha \geq 3$,  including the critical case $\alpha = 3$.  To prove weak convergence of the trajectories, we adapt the techniques used in~\cite{jang-ryu} to establish convergence of trajectories in finite-dimensional spaces for the Su–Boyd–Cand\`es system with vanishing damping.  For the corresponding discrete-time result in Hilbert spaces, see~\cite{bot-fadili-nguyen}.

\section{Existence,  uniqueness and convergence rates}\label{sec2}

\subsection{Lagrangian properties and optimality conditions}

Recall the saddle point problem associated to the constrained optimization problem \eqref{eq:constrained-optimization-problem},  given by
\begin{align*}
    \min_{x\in\mathcal{X}}\max_{\lambda\in\mathcal{Y}} \mathcal{L}(x,\lambda).
\end{align*}
In the setting established in~\eqref{eq:setting}, observe that $\mathcal{L}$ is convex in the variable $x\in\mathcal{X}$ and affine in the variable $\lambda\in\mathcal{Y}$.  From the theory of convex duality, we know that given a saddle point $(x_*,\lambda_*)$ of $\mathcal{L}$,  $x_*$ is an optimal solution of~\eqref{eq:constrained-optimization-problem} and $\lambda_*\in\mathcal{Y}$ is an optimal solution of the Lagrange dual problem of~\eqref{eq:constrained-optimization-problem}.  Such a pair is therefore also called a \emph{primal-dual optimal solution of~\eqref{eq:constrained-optimization-problem}}.  Conversely,  under a suitable constraint qualification, every primal optimal solution admits a dual optimal solution such that the resulting pair is a saddle point; see~\cite{bauschke-combettes, bot}. In the present paper, the existence of a saddle point is assumed directly through $\mathbb{S} \neq \varnothing$.  Finally, notice that the system of primal-dual optimality conditions is given by
\begin{align*}
    (x_*,\lambda_*) \in\mathbb{S} \Leftrightarrow \begin{cases}
        \nabla_x\mathcal{L}(x_*,\lambda_*) = 0
        \\ \nabla_\lambda \mathcal{L}(x_*,\lambda_*) = 0
    \end{cases} \Leftrightarrow \begin{cases}
        \nabla f(x_*) + A^*\lambda_* = 0
        \\ Ax_*- b = 0
    \end{cases}\Leftrightarrow \begin{cases}
        \nabla_x\mathcal{L}_\beta(x_*,\lambda_*) = 0,
        \\ \nabla_\lambda\mathcal{L}_\beta(x_*,\lambda_*) = 0,
    \end{cases}
\end{align*}
where $A^*:\mathcal{Y}\rightarrow\mathcal{X}$ denotes the adjoint operator of $A$.  Thus the sets of saddle points of $\mathcal{L}$ and $\mathcal{L}_\beta$ are identical.

It is well known (see, for instance, \cite[Proposition A.4]{bot-nguyen}) that,  for every $(x_1, \lambda_1), (x_2, \lambda_2) \in \mathbb{S}$, we have
$$\nabla f(x_1) = \nabla f(x_2) \quad \mbox{and} \quad A^* \lambda_1 = A^*\lambda_2.$$

\subsection{Existence of solutions and Lyapunov analysis}

Before moving to the convergence results, first prove the following theorem on the existence and uniqueness of solutions of~\eqref{eq:system-without-lagrangian}.
\begin{thm}\label{thm:existence-uniqueness-solution-to-this-system}
    In addition to the setting established above, assume that the Brownian motions $W_X$ and $W_\Lambda$ are independent and that
    \begin{align*}
    \max \left (\sup_{t\geq t_0}\|\sigma_X(t)\|_{HS},\sup_{t\geq t_0}\|\sigma_\Lambda(t)\|_{HS}\right) \leq \sigma_* < +\infty.
    \end{align*}    
    Then, there exists a unique strong solution $(X,\Lambda,Y,\Upsilon)$ of the system~\eqref{eq:system-without-lagrangian} such that $(X,\Lambda,Y,\Upsilon)\in S^\nu_{\mathcal{X}\times\mathcal{Y}\times\mathcal{X}\times\mathcal{Y}}$ for $\nu\geq 2$.
\end{thm}
\begin{proof}
    First, observe for $T > t_0$ that there exists a constant $C_T >0$ such that
    \begin{align*}
        & \ \left\|\begin{pmatrix}
            Y(t)
            \\ -\frac{\alpha}{t}Y(t) - \nabla f(X(t)) - A^*(\Lambda(t) + \theta t \Upsilon(t)) - \beta A^*(AX(t) - b)
            \\ \Upsilon(t)
            \\ -\frac{\alpha}{t}\Upsilon(t) + A(X(t) + \theta t Y(t)) - b
        \end{pmatrix}\right\| + \left\|\begin{pmatrix}
            0
            \\ \sigma_X(t)
            \\ 0
            \\ \sigma_\Lambda(t)
        \end{pmatrix}\right\|_{HS}
        \\
        = & \ \left(\|Y(t)\|^2 + \left\|\frac{\alpha}{t}Y(t) + \nabla f(X(t)) + A^*(\Lambda(t) + \theta t \Upsilon(t)) + \beta A^*(AX(t)-b)\right\|^2 + \|\Upsilon(t)\|^2\right.
        \\&\qquad\qquad\left.+ \left\|\frac{\alpha}{t}\Upsilon(t) - A(X(t) + \theta tY(t)) + b\right\|^2\right)^\frac{1}{2} + \left(\|\sigma_X(t)\|^2_{HS} + \|\sigma_\Lambda(t)\|^2_{HS}\right)^\frac{1}{2}
        \\
        \leq & \ C_T \left(\left\|\begin{pmatrix}
            X(t)
            \\ Y(t)
            \\ \Lambda(t)
            \\ \Upsilon(t)
        \end{pmatrix}\right\| + 1\right),
    \end{align*}
    thus checking the first requirement for Theorem~\ref{thm:existence-uniqueness-solutions}. Using similar estimations for $\left\|\begin{pmatrix}
        X_1(t) - X_2(t)
        \\ Y_1(t) - Y_2(t)
        \\ \Lambda_1(t) - \Lambda_2(t)
        \\ \Upsilon_1(t) - \Upsilon_2(t)
    \end{pmatrix}\right\|$ yields the second necessary condition. This means that we can apply Theorem~\ref{thm:existence-uniqueness-solutions} to obtain the existence of a unique strong solution $\in S_\mathcal{H}^\nu[t_0,T]$ of~\eqref{eq:system-without-lagrangian} for every $\nu\geq 2$. Since $T>t_0$ was arbitrary and uniqueness ensures that the
solutions agree on overlapping intervals, the conclusion follows.
\end{proof}

Now that we have established the existence and uniqueness of the solution and some of its properties, we are ready to move to the long-time analysis of~\eqref{eq:system-without-lagrangian}.  We begin by introducing the following energy function.  For $(x_*, \lambda_*) \in \mathbb{S}$,  let
\begin{align*}
    \mathcal{E}_{(x_*,\lambda_*)}(t,x,\lambda, y, \upsilon):= \theta^2 t^2\big(\mathcal{L}_\beta(x,\lambda_*) - \mathcal{L}_\beta(x_*,\lambda)\big) + \frac{1}{2}\|q_\theta(t,x,\lambda,y,\upsilon)\|^2 + \frac{\xi}{2}\|(x,\lambda) - (x_*,\lambda_*)\|^2,
\end{align*}
where
\begin{align*}
    q_\theta(t,x,\lambda,y,\upsilon) & := (x,\lambda) - (x_*, \lambda_*) + \theta t(y,\upsilon) = (x-x_* + \theta t y, \lambda - \lambda_* + \theta t \upsilon),
    \\ \xi & :=  \alpha\theta - \theta - 1 \geq 0.
\end{align*}

This energy function is central to our Lyapunov-type convergence analysis, which begins with the following lemma.

\begin{lem}\label{lem:estimate-derivative-energy-function}
    Let $(X,\Lambda,Y,\Upsilon)\in S_{\mathcal{X}\times\mathcal{Y}\times\mathcal{X}\times\mathcal{Y}}^\nu$, $\nu \geq 2$,  be a strong solution of~\eqref{eq:system-without-lagrangian} and $(x_*,\lambda_*)\in\mathbb{S}$. Then, for every $t\geq t_0$, it holds
    \begin{align*}
        &d\mathcal{E}_{(x_*,\lambda_*)}(t,X(t),\Lambda(t),Y(t),\Upsilon(t))
        \\ \leq &  \ \left(-\theta^2 t\frac{1-2\theta}{\theta}(\mathcal{L}_\beta(X(t),\lambda_*) - \mathcal{L}_\beta(x_*,\Lambda(t))) - \frac{1}{2}\beta\theta t\|AX(t)-b\|^2 - \xi\theta t \|(Y(t),\Upsilon(t))\|^2\right)dt
        \\ & \ + \langle \theta t(X(t)-x_* + \theta tY(t)), \sigma_X(t) dW_X(t)\rangle + \langle \theta t(\Lambda(t)-\lambda_* + \theta t\Upsilon(t)), \sigma_\Lambda(t)dW_\Lambda(t)\rangle
        \\ & \ + \frac{1}{2}\theta^2t^2\big(\trace_{\mathcal{X}}(\sigma_X(t)\sigma_X(t)^*)+ \trace_{\mathcal{Y}}(\sigma_\Lambda(t)\sigma_\Lambda(t)^*)\big)dt.
    \end{align*}
\end{lem}
\begin{proof}
    In order to make the rather long calculation that is necessary for this proof more easily readable, we begin with the component $q_\theta$ of the energy function and observe, using It\^{o}'s formula (Proposition~\ref{prop:ito-formula}), that,  for every $t\geq t_0$, it holds
    \begin{align*}
        &d\left(\frac{1}{2}\|q_\theta(t,X(t),\Lambda(t),Y(t),\Upsilon(t))\|^2\right)
        \\ = & \ \Bigg(\langle (X(t),\Lambda(t)) - (x_*,\lambda_*) + \theta t (Y(t),\Upsilon(t)), \theta(Y(t),\Upsilon(t))\rangle + \langle X(t)-x_* + \theta tY(t), Y(t)\rangle
        \\& \ + \left\langle \theta t (X(t)-x_* + \theta t Y(t)), -\frac{\alpha}{t}Y(t) - \nabla f(X(t)) - A^*(\Lambda(t) + \theta t\Upsilon(t)) - \beta A^*(AX(t)-b)\right\rangle
        \\& \ + \langle \Lambda(t)-\lambda_* + \theta t \Upsilon(t), \Upsilon(t)\rangle + \left\langle \theta t(\Lambda(t)-\lambda_* + \theta t \Upsilon(t)), -\frac{\alpha}{t}\Upsilon(t) + A(X(t) + \theta t Y(t)) - b\right\rangle\Bigg)dt
        \\& \ + \frac{1}{2}\theta^2t^2 \big (\trace_{\mathcal{X}}(\sigma_X(t)\sigma_X(t)^*) + \trace_{\mathcal{Y}}(\sigma_\Lambda(t)\sigma_\Lambda(t)^*)\big)dt + \langle \theta t(X(t)-x_*+\theta tY(t), \sigma_X(t)dW_X(t)\rangle
        \\& \ + \langle \theta t(\Lambda(t) - \lambda_* + \theta t\Upsilon(t)), \sigma_\Lambda(t) dW_\Lambda(t)\rangle.
    \end{align*}
    Now recall that $\xi = \alpha\theta-\theta-1$ and consider the $dt$-part without the trace term:
    \begin{align*}
        & \ \theta\langle (X(t),\Lambda(t)) - (x_*,\lambda_*), (Y(t),\Upsilon(t))\rangle + \theta^2 t\|(Y(t),\Upsilon(t))\|^2 + \langle X(t)-x_*, Y(t)\rangle + \theta t\|Y(t)\|^2
        \\& \  - \alpha\theta\langle X(t)-x_*, Y(t)\rangle - \alpha\theta^2 t\|Y(t)\|^2 - \theta t \langle X(t)-x_*, \nabla f(X(t))\rangle - \theta^2 t^2\langle \nabla f(X(t)), Y(t)\rangle
        \\& \ - \theta t \langle X(t) - x_*, A^* \lambda (t)\rangle - \theta^2 t^2\langle Y(t), A^* \Lambda(t)\rangle - \theta^2 t^2 \langle X(t)-x_*, A^* \Upsilon(t)\rangle
        \\& \ - \theta^3 t^3 \langle Y(t), A^*\Upsilon(t)\rangle - \theta t \beta\langle X(t)-x_*, A^*(AX(t)-b)\rangle - \theta^2 t^2\beta\langle Y(t), A^*(AX(t)-b)\rangle
        \\& \ + \langle \Lambda(t)-\lambda_*, \Upsilon(t)\rangle + \theta t \|\Upsilon(t)\|^2 - \theta\alpha\langle \Lambda(t)-\lambda_*, \Upsilon(t)\rangle - \theta^2 t\alpha\|\Upsilon(t)\|^2 + \theta t \langle \Lambda(t)-\lambda_*, AX(t)-b\rangle
        \\& \ + \theta^2t^2\langle \Upsilon(t), AX(t)-b\rangle+ \theta^2 t^2\langle \Lambda(t)-\lambda_*, AY(t)\rangle + \theta^3 t^3 \langle \Upsilon(t), AY(t)\rangle
        \\= &  -(-\theta-1+\alpha\theta)\langle (X(t),\Lambda(t)) - (x_*,\lambda_*), (Y(t), \Upsilon(t))\rangle - (-\theta-1+\alpha\theta)\theta t\|(Y(t),\Upsilon(t))\|^2
        \\& \ - \theta t (\langle X(t)-x_*,\nabla f(X(t))\rangle + \langle X(t)-x_*, A^*\Lambda(t)\rangle + \beta\langle X(t)-x_*,A^*(AX(t)-b)\rangle
        \\& \ - \langle \Lambda(t)-\lambda_*,A(X(t)-x_*)\rangle)
        \\& \ - \theta^2t^2(\langle \nabla f(X(t)),Y(t)\rangle + \langle Y(t),A^*\Lambda(t)\rangle + \beta\langle Y(t),A^*(AX(t)-b)\rangle - \langle \Lambda(t)-\lambda_*, AY(t)\rangle)
        \\ = & -\xi\langle (X(t),\Lambda(t))- (x_*,\lambda_*), (Y(t), \Upsilon(t))\rangle - \xi\theta t\|(Y(t),\Upsilon(t))\|^2
        \\& \ - \theta t \langle (\nabla_x\mathcal{L}_\beta(X(t),\lambda_*),0), (X(t),\Lambda(t))-(x_*,\lambda_*)\rangle - \theta^2t^2\langle (\nabla_x\mathcal{L}_\beta(X(t),\lambda_*),0), (Y(t),\Upsilon(t))\rangle.
    \end{align*}
Consequently,  for every $t\geq t_0$, 
    \begin{align}\label{eq:estimate-derivative-energy}
    \begin{split}
        & \ d\mathcal{E}_{(x_*,\lambda_*), \alpha,\theta}(t,X(t),\Lambda(t),Y(t),\Upsilon(t))
        \\= & \ \Big(2\theta^2 t(\mathcal{L}_\beta(X(t),\lambda_*) - \mathcal{L}_\beta(x_*,\Lambda(t))) + \theta^2t^2\langle (\nabla_x\mathcal{L}_\beta(X(t),\lambda_*),0), (Y(t), \Upsilon(t))\rangle\Big)dt
        \\& \ + d\left(\frac{1}{2}\|q_\theta(t,X(t),\Lambda(t),Y(t),\Upsilon(t))\|^2\right) + \xi\langle (X(t), \Lambda(t)) - (x_*,\lambda_*), (Y(t),\Upsilon(t))\rangle dt
        \\ = & \Big(2\theta^2 t(\mathcal{L}_\beta(X(t),\lambda_*) - \mathcal{L}_\beta(x_*,\Lambda(t))) + \theta^2 t^2\langle (\nabla_x\mathcal{L}_\beta(X(t),\lambda_*),0), (Y(t),\Upsilon(t))\rangle
        \\& \ - \xi\langle (X(t),\Lambda(t)) - (x_*,\lambda_*), (Y(t),\Upsilon(t))\rangle - \xi\theta t\|(Y(t),\Upsilon(t))\|^2
        \\& \ - \theta t \langle (\nabla_x\mathcal{L}_\beta(X(t),\lambda_*),0), (X(t),\Lambda(t))-(x_*,\lambda_*) \rangle - \theta^2 t^2 \langle (\nabla_x\mathcal{L}_\beta(X(t),\lambda_*), 0), (Y(t),\Upsilon(t))\rangle
        \\& \ +\xi\langle (X(t),\Lambda(t)) - (x_*,\lambda_*), (Y(t),\Upsilon(t))\rangle + \frac{1}{2}\theta^2 t^2\big (\trace_{\mathcal{X}}(\sigma_X(t)\sigma_X(t)^*) + \trace_{\mathcal{Y}}(\sigma_\Lambda(t)\sigma_\Lambda(t)^*)\big)\Big)dt
        \\& \ +\langle \theta t (X(t)-x_*+\theta t Y(t)), \sigma_X(t) dW_X(t)\rangle + \langle \theta t(\Lambda(t)-\lambda_* + \theta t\Upsilon(t)), \sigma_\Lambda(t) dW_\Lambda(t)\rangle.
    \end{split}
    \end{align}
    From the fact that $f$ is convex and $Ax_* = b$, it follows,  for every $t\geq t_0$, 
    \begin{align}\label{eq:estimare-inner-product-derivative-langrangian}
    \begin{split}
        & - \langle (\nabla_x\mathcal{L}_\beta(X(t),\lambda_*),0), (X(t),\Lambda(t)) - (x_*,\lambda_*)\rangle
        \\
= & -\langle \nabla f(X(t)), X(t)-x_*\rangle - \langle A^*\lambda_*, X(t)-x_*\rangle - \beta\langle A^*(AX(t)-b), X(t)-x_*\rangle
        \\
\leq & - (f(X(t)) - f(x_*)) - \langle \lambda_*, AX(t)-b\rangle - \beta\|AX(t)-b\|^2
        \\
= & -\big(\mathcal{L}_\beta(X(t), \lambda_*) - \mathcal{L}_\beta(x_*,\Lambda(t))\big) - \frac{\beta}{2}\|AX(t)-b\|^2.
    \end{split}
    \end{align}
    Multiplying this inequality by $\theta t$ and substituting the resulting bound into ~\eqref{eq:estimate-derivative-energy},  we obtain,  for every $t\geq t_0$, 
    \begin{align*}
        & \ d\mathcal{E}_{(x_*,\lambda_*),\alpha,\theta}(t,X(t),\Lambda(t),Y(t),\Upsilon(t))
        \\ \leq & \ \Big(-\theta^2t\frac{1-2\theta}{\theta}(\mathcal{L}_\beta(X(t),\lambda_*)-\mathcal{L}_\beta(x_*,\Lambda(t))) - \frac{1}{2}\beta\theta t \|AX(t)-b\|^2 - \xi\theta t\|(Y(t),\Upsilon(t))\|^2\Big)dt
        \\& \ + \langle \theta t (X(t)-x_*+\theta t Y(t)), \sigma_X(t) dW_X(t)\rangle + \langle \theta t(\Lambda(t)-\lambda_* + \theta t\Upsilon(t)), \sigma_\Lambda(t) dW_\Lambda(t))\rangle
        \\& \ + \frac{1}{2}\theta^2 t^2(\trace_{\mathcal{X}}\big(\sigma_X(t)\sigma_X(t)^*) + \trace_{\mathcal{Y}}(\sigma_\Lambda(t)\sigma_\Lambda(t)^*)\big)dt,
    \end{align*}
    as claimed.
\end{proof}

We now state the main theorem of this section, which establishes the convergence rates for the stochastic primal–dual system.

\begin{thm}\label{thm:convergence-analysis}
    Let $(X,\Lambda,Y,\Upsilon)\in S_{\mathcal{X}\times\mathcal{Y}\times\mathcal{X}\times\mathcal{Y}}^\nu$, $\nu \geq 2$,  be a strong solution of ~\eqref{eq:system-without-lagrangian} and $(x_*,\lambda_*)\in\mathbb{S}$. Assume that $t\mapsto t\|\sigma_X(t)\|_{HS}$ and $t\mapsto t\|\sigma_\Lambda(t)\|_{HS}$ are square-integrable. Then the following assertions hold:
    \begin{enumerate}[(i)]
        \item \begin{align*}
            &\sup_{T\geq t_0}\mathbb{E}\left(\int_{t_0}^{T}(1-2\theta)t(\mathcal{L}_\beta(X(t),\lambda_*)-\mathcal{L}_\beta(x_*,\Lambda(t)))dt\right) < +\infty,
            \\& \sup_{T\geq t_0}\mathbb{E}\left(\int_{t_0}^{T}\beta t\|AX(t) - b\|^2dt\right) < +\infty,  \quad \sup_{T\geq t_0}\mathbb{E}\left(\int_{t_0}^{T}\xi t\|(Y(t),\Upsilon(t))\|^2dt\right)<+\infty,
        \end{align*}
        and
        \begin{align*}
            &\int_{t_0}^{+\infty}(1-2\theta)t(\mathcal{L}_\beta(X(t),\lambda_*)-\mathcal{L}_\beta(x_*,\Lambda(t)))dt < +\infty \ \mbox{a.s.},
            \\& \int_{t_0}^{+\infty} \beta t\|AX(t) - b\|^2dt < +\infty \ \mbox{a.s.}, \quad \int_{t_0}^{+\infty} \xi t\|(Y(t),\Upsilon(t))\|^2 dt < +\infty \ \mbox{a.s.}
        \end{align*}
    \item The primal-dual trajectory $(X(t),\Lambda(t))_{t \geq t_0}$ is bounded,
    \begin{align*}
        \|(Y(t),\Upsilon(t))\| = \mathcal{O}\left(\frac{1}{t}\right) \ \mbox{a.s. as} \ t\rightarrow +\infty,
    \end{align*}
and
    \begin{align*}
        \mathcal{L}_\beta(X(t),\lambda_*) - \mathcal{L}_\beta(x_*,\Lambda(t)) = \mathcal{O}\left(\frac{1}{t^2}\right) \ \mbox{a.s. as} \ t\rightarrow +\infty.
    \end{align*}
In addition,
    \begin{align*}
        \|AX(t)-b\| = \mathcal{O}\left(\frac{1}{t^2}\right),  \qquad  |f(X(t))-f_*| = \mathcal{O}\left(\frac{1}{t^2}\right)  \ \mbox{a.s. as} \ t\rightarrow +\infty,
    \end{align*}
  and
    \begin{align*}
        \|A^*(\Lambda(t)-\lambda_*)\| = \mathcal{O}\left(\frac{1}{t}\right) \ \mbox{a.s. as} \ t\rightarrow +\infty.
    \end{align*}
   These same statements hold in expectation: $(\mathbb{E}(\|(X(t),\Lambda(t))\|))_{t \geq t_0}$ is bounded,
    \begin{align*}
        \mathbb{E}(\|(Y(t),\Upsilon(t))\|) = \mathcal{O}\left(\frac{1}{t}\right) \ \mbox{as} \ t\rightarrow +\infty,
    \end{align*}
and
    \begin{align*}
        \mathbb{E}(\mathcal{L}_\beta(X(t),\lambda_*) - \mathcal{L}_\beta(x_*,\Lambda(t))) = \mathcal{O}\left(\frac{1}{t^2}\right) \ \mbox{as} \ t\rightarrow +\infty.
    \end{align*}
In addition,
    \begin{align*}
        \mathbb{E}(\|AX(t)-b\|) = \mathcal{O}\left(\frac{1}{t^2}\right) \ \mbox{as} \ t\rightarrow +\infty, \qquad  \mathbb{E}(|f(X(t))-f_*|) = \mathcal{O}\left(\frac{1}{t^2}\right) \ \mbox{as} \ t\rightarrow +\infty,
    \end{align*}
    and
    \begin{align*}
        \mathbb{E}(\|A^*(\Lambda(t)-\lambda_*)\|) = \mathcal{O}\left(\frac{1}{t}\right) \ \mbox{as} \ t\rightarrow +\infty.
    \end{align*}
    \end{enumerate}
\end{thm}
\begin{proof}
    From Lemma~\ref{lem:estimate-derivative-energy-function}, we know that, denoting the difference between the right- and left-hand sides in the statement by $u(t) dt$ with $ u(t) :=\theta t\left(\langle\nabla f(X(t)),X(t)-x_*\rangle -f(X(t))+f_* \right) \geq 0$,  for every $t\geq t_0$, it holds
    \begin{align}\label{eq:energy-function-integral-rep}
    \begin{split}
        & \ \mathcal{E}_{(x_*,\lambda_*)}(t,X(t),\Lambda(t),Y(t),\Upsilon(t))
        \\= & \  \mathcal{E}_{(x_*,\lambda_*)}(t_0,X(t_0),\Lambda(t_0),Y(t_0),\Upsilon(t_0))
        \\& \ \begin{rcases}+ \int_{t_0}^{t} - \theta(1-2\theta)s \big (\mathcal{L}_\beta(X(s),\lambda_*) - \mathcal{L}_\beta(x_*,\Lambda(s))\big) - \frac{1}{2}\beta\theta s \|AX(s)-b\|^2 - \xi\theta s \|(Y(s),\Upsilon(s))\|^2 ds
        \\- \int_{t_0}^{t} u(s)ds
        \end{rcases}=:-U(t)
        \\& \ + \underbrace{\int_{t_0}^{t} \langle \theta s (X(s)-x_* + \theta s Y(s)), \sigma_X(s)dW_X(s)\rangle + \int_{t_0}^{t}\langle \theta s(\Lambda(s) - \lambda_* + \theta s\Upsilon(s)), \sigma_\Lambda(s) dW_\Lambda(s)\rangle}_{=:N(t)}
        \\ & \ + \underbrace{\int_{t_0}^{t}\frac{1}{2}\theta^2s^2\big (\trace_{\mathcal{X}}(\sigma_X(s)\sigma_X(s)^*) + \trace_{\mathcal{Y}}(\sigma_\Lambda(s)\sigma_\Lambda(s)^*)\big)ds}_{=:A(t)}.
    \end{split}
    \end{align}
    First, we shall show that $N(t)$ is a square-integrable martingale: Let $T>t_0$ and $t\in[t_0,T]$. Then,
    \begin{align*}
        & \ \mathbb{E}\left(\int_{t_0}^{t}\|\sigma_X(s)^*\theta s(X(s)-x_*+\theta sY(s))\|^2 ds\right)
        \\ \leq & \ \mathbb{E}\left(\int_{t_0}^{t}3\theta^2s^2\|\sigma_X(s)\|^2(\|X(s)\|^2 + \|x_*\|^2 + \theta^2 s^2 \|Y(s)\|^2) ds\right)
        \\ \leq & \  3\theta^2t^2\mathbb{E}\left(\sup_{s\in[t_0,t]} \|X(s)\|^2 + \|x_*\|^2 + \theta^2 t^2\sup_{s\in[t_0,t]}\|Y(s)\|^2\right)\int_{t_0}^{t} \|\sigma_X(s)\|_{HS}^2ds < +\infty
    \end{align*}
    and an analogous argument for the second summand of $N(t)$ show the necessary conditions for $N(t)$ to be a square-integrable martingale, as established in Proposition~\ref{prop:ito-formula}. Hence, taking the expected value of~\eqref{eq:energy-function-integral-rep} gives, for every $t \geq t_0$,
    \begin{align*}
        & \ \mathbb{E}\left(\mathcal{E}_{(x_*,\lambda_*)}(t,X(t),\Lambda(t),Y(t),\Upsilon(t))\right) + \mathbb{E}\left(U(t)\right) \\ 
\leq & \  \mathbb{E}(\mathcal{E}_{(x_*,\lambda_*)}(t_0,X(t_0),\Lambda(t_0),Y(t_0),\Upsilon(t_0))) + \mathbb{E}(A(\infty)):=C_E < +\infty,
    \end{align*}
where $A(\infty) := \lim_{t \to +\infty} A(t)$. Thus
$$\sup_{t \geq t_0} \mathbb{E}\left(\mathcal{E}_{(x_*,\lambda_*)}(t,X(t),\Lambda(t),Y(t),\Upsilon(t))\right) < +\infty \quad \mbox{and} \quad \sup_{t \geq t_0} \mathbb{E}\left(U(t)\right) < +\infty, $$
which yields the claimed estimates in the first part of $(i)$. 

To establish the second statement of $(i)$,  by Theorem~\ref{thm:A.9-in-paper},  we obtain that $\mathcal{E}_{(x_*,\lambda_*)}(t,X(t),\Lambda(t),Y(t),\Upsilon(t))$ and $U(t)$ converge to a finite limit almost surely as $t\rightarrow +\infty$.  In particular, this means that every summand of $U(t)$ converges as $t\rightarrow +\infty$.   Therefore,  almost surely,
    \begin{align*}
        &\int_{t_0}^{+\infty} (1-2\theta)s(\mathcal{L}_\beta(X(s),\lambda_*) - \mathcal{L}_\beta(x_*,\Lambda(s)))ds < +\infty,
        \\& \int_{t_0}^{+\infty} \beta s\|AX(s)-b\|^2ds < +\infty,  \quad  \int_{t_0}^{+\infty} \xi s\|(Y(s),\Upsilon(s))\|^2ds < +\infty,
    \end{align*}
    as claimed.

In order to prove $(ii)$,  we recall that $t \mapsto \|q_\theta(t,X(t),\Lambda(t),Y(t),\Upsilon(t))\|$ is bounded almost surely and in expectation. Observe that, for every $t \geq t_0$,
\begin{align*}
    d\left(t^\frac{1}{\theta}((X(t),\Lambda(t))-(x_*,\lambda_*))\right) = \frac{1}{\theta}t^{\frac{1}{\theta}-1}q_\theta(t,X(t),\Lambda(t),Y(t),\Upsilon(t))
\end{align*}
and thus
\begin{align*}
    t^\frac{1}{\theta}((X(t),\Lambda(t))-(x_*,\lambda_*)) = \int_{t_0}^{t}\frac{1}{\theta}s^{\frac{1}{\theta}-1}q_\theta(s,X(s),\Lambda(s),Y(s),\Upsilon(s))ds + t_0^\frac{1}{\theta}(X(t_0),\Lambda(t_0)),
\end{align*}
so,
\begin{align}\label{eq:estimate-norm-trajectory}
    \left\|((X(t),\Lambda(t))-(x_*,\lambda_*))\right\| \leq \frac{1}{t^\frac{1}{\theta}}\int_{t_0}^{t} \frac{1}{\theta} s^{\frac{1}{\theta}-1}\|q_\theta(s,X(s),\Lambda(s),Y(s),\Upsilon(s))\|ds + \frac{t_0^\frac{1}{\theta}}{t^\frac{1}{\theta}}\|(X(t_0),\Lambda(t_0))-(x_*,\lambda_*)\|,
\end{align}
hence, using the fact that $t \mapsto q_\theta(t,X(t),\Lambda(t),Y(t),\Upsilon(t))$ is bounded a.s., we obtain
\begin{align}\label{eq:bounded-trajectory-1-t-derivative}
    \sup_{t\geq t_0} \|(X(t),\Lambda(t))\| < +\infty \quad \mbox{a.s. and} \quad \sup_{t\geq t_0} t\|(Y(t),\Upsilon(t))\| < +\infty \ \mbox{a.s.}.
\end{align}

Since
\[
\sup_{t\geq t_0}
\mathbb E\bigl(\|q_\theta(t,X(t),\Lambda(t),Y(t),\Upsilon(t))\|^2\bigr)
\leq 2C_E,
\]
it follows from the Cauchy--Schwarz inequality that
\[
\sup_{t\geq t_0}
\mathbb E\bigl(\|q_\theta(t,X(t),\Lambda(t),Y(t),\Upsilon(t))\|\bigr)
\leq \sqrt{2C_E}.
\]
Taking the expectation in (7) and using Tonelli's theorem yields, for every $t \geq t_0$,
\begin{align*}
\mathbb E\bigl(\|(X(t),\Lambda(t))-(x_*,\lambda_*)\|\bigr) & \leq
\left(\frac{t_0}{t}\right)^{\frac{1}{\theta}}
\|(X(t_0),\Lambda(t_0))-(x_*,\lambda_*)\| + 
\frac{\sqrt{2C_E}}{\theta t^{\frac{1}{\theta}}}
\int_{t_0}^t s^{\frac{1}{\theta}-1}\,ds\\
& =
\left(\frac{t_0}{t}\right)^{\frac{1}{\theta}}
\|(X(t_0),\Lambda(t_0))-(x_*,\lambda_*)\|
+\left(1-\left(\frac{t_0}{t}\right)^{\frac{1}{\theta}}\right)\sqrt{2C_E}.
\end{align*}
Consequently,
\[
\sup_{t\geq t_0}
\mathbb E\bigl(\|(X(t),\Lambda(t))\|\bigr)<+\infty \quad \mbox{and} \quad \sup_{t\geq t_0}t\,\mathbb E\bigl(\|(Y(t),\Upsilon(t))\|\bigr)
<+\infty.
\]

The $\mathcal{O}\left(\frac{1}{t^2}\right)$ convergence rate for  $\mathcal{L}_\beta(X(t),\lambda_*) - \mathcal{L}_\beta(x_*,\Lambda(t))$ as $t \to +\infty$ then follows immediately,  both almost surely and in expectation.

Next, to prove the fast convergence rate for the feasibility residual, set
\begin{align*}
    P_\Lambda(t,\lambda,\upsilon):=(\alpha-1)(\lambda-\lambda_*) + t\upsilon.
\end{align*}
Then, by It\^{o}'s formula, for every $t \geq t_0$,
\begin{align*}
    dP_\Lambda(t,\Lambda(t),\Upsilon(t)) &= (\alpha-1)d\Lambda(t) + \Upsilon(t)dt + td\Upsilon(t) = \alpha\Upsilon(t)dt + td\Upsilon(t)
    \\&= t(AX(t)-b)dt + \theta t^2AY(t)dt + t\sigma_\Lambda(t)dW_\Lambda(t)
    \\&=t(AX(t)-b)dt + \theta t^2 d(AX(t)-b) + t\sigma_\Lambda(t)dW_\Lambda (t).
\end{align*}
Hence,  we have, for every $t \geq t_0$,
\begin{align}\label{eq:rlambda}
\begin{split}
    R_\Lambda(t) := & \ P_\Lambda(t,\Lambda(t),\Upsilon(t))-P_\Lambda(t_0,\Lambda(t_0),\Upsilon(t_0)) + \theta t_0^2(AX(t_0)-b) - \int_{t_0}^{t}  s\sigma_\Lambda(s)dW_\Lambda(s)
    \\ = & \ \theta t^2(AX(t)-b)+(1-2\theta)\int_{t_0}^{t} s(AX(s)-b)ds.
\end{split}
\end{align}
First, we show that $(R_\Lambda(t))_{t \geq t_0}$ is bounded a.s.  To this end, observe that  $(P_\Lambda(t,\Lambda(t),\Upsilon(t)))_{t \geq t_0}$ remains bounded a.s., which follows immediately from its definition and~\eqref{eq:bounded-trajectory-1-t-derivative}. Further, $\int_{t_0}^{t} s\sigma_\Lambda(s)dW_\Lambda(s)$ is a square-integrable martingale with
\begin{align}\label{eq:expectation-of-diffusion-integral-bounded}
\begin{split}
        & \ \sup_{t\geq t_0} \mathbb{E}\left(\left\|\int_{t_0}^{t} s\sigma_\Lambda(s)dW_\Lambda(s)\right\|\right) \leq \sup_{t \geq t_0} \mathbb{E}\left(\left\|\int_{t_0}^{t}s\sigma_\Lambda(s)dW_\Lambda(s) \right\|^2 \right)^\frac{1}{2}
        \\
= & \  \sup_{t \geq t_0} \left (\int_{t_0}^{t} s^2\|\sigma_\Lambda(s)\|_{HS}^2ds \right)^\frac{1}{2} \leq \left(\int_{t_0}^{+\infty} s^2\|\sigma_\Lambda(s)\|_{HS}^2ds\right)^\frac{1}{2} < +\infty.
\end{split}
\end{align}
Invoking Theorem \ref{thm:doob},  there exists a random variable $\int_{t_0}^{+\infty} s\sigma_\Lambda(s)dW_\Lambda(s)$ such that
\begin{align*}
    \int_{t_0}^{t} s\sigma_\Lambda(s)dW_\Lambda(s) \rightarrow \int_{t_0}^{+\infty} s\sigma_\Lambda(s)dW_\Lambda(s) \ \mbox{a.s. as} \ t\rightarrow +\infty.
\end{align*}
In particular, the integral is bounded, therefore $(R_\Lambda(t))_{t \geq t_0}$ is bounded almost surely.  Now define, for every $t \geq t_0$, 
\begin{align*}
    q_X(t):= \int_{t_0}^{t} s(AX(s)-b)ds,
\end{align*}
and note that
\begin{align*}
    td(q_X(t)) + \underbrace{\left(\frac{1}{\theta}-2\right)}_{=:\gamma \geq 0}q_X(t)dt = \frac{R_\Lambda(t)}{\theta}dt,
\end{align*}
so
\begin{align*}
    d(t^\gamma q_X(t)) = \frac{t^{\gamma-1}}{\theta}R_\Lambda(t)dt.
\end{align*}
Thus, for every $t \geq t_0$,
\begin{align*}
    q_X(t) = \frac{1}{t^\gamma \theta}\int_{t_0}^{t} s^{\gamma-1} R_\Lambda(s)ds.
\end{align*}
Incorporating this into \eqref{eq:rlambda}, it follows, for every $t \geq t_0$,
\begin{align*}
  AX(t)-b = \frac{R_\Lambda(t)}{\theta t^2} - \frac{\gamma}{\theta t^{\gamma + 2}}\int_{t_0}^{t} s^{\gamma-1} R_\Lambda(s) ds,
\end{align*}
thus
\begin{align}\label{eq:estimate-feasibility-gap}
    \|AX(t)-b\| \leq \frac{\|R_\Lambda(t)\|}{\theta t^2} + \frac{\gamma}{\theta t^{\gamma + 2}}\int_{t_0}^{t} s^{\gamma-1} \|R_\Lambda(s)\|ds \leq \sup_{s\geq t_0}\|R_\Lambda(s)\| \left(\frac{1}{\theta t^2} + \frac{t^\gamma-t_0^\gamma}{\theta t^{\gamma+2}}\right) \leq \frac{2}{\theta t^2} \sup_{s\geq t_0}\|R_\Lambda(s)\|.
\end{align}
This proves that $ \|AX(t)-b\| = \mathcal{O}\left(\frac{1}{t^2}\right)$ almost surely as $t \to +\infty$. 

Combining ~\eqref{eq:bounded-trajectory-1-t-derivative} and \eqref{eq:expectation-of-diffusion-integral-bounded}, we obtain that  $\sup_{t \geq t_0}\mathbb{E}\left(\|R_\Lambda(t)\|\right) < +\infty$.  Taking the expectation in the first inequality of~\eqref{eq:estimate-feasibility-gap} and using Tonelli's theorem, we obtain,  for every $t \geq t_0$,
\begin{align*}
  \mathbb{E}(\|AX(t)-b\|) \leq \mathbb{E}\left(\frac{\|R_\Lambda(t)\|}{\theta t^2}\right) + \frac{\gamma}{\theta t^{\gamma + 2}}\mathbb{E}\left(\int_{t_0}^{t} s^{\gamma-1} \|R_\Lambda(s)\|ds\right) \leq \frac{2}{\theta t^2} \sup_{s\geq t_0}\mathbb{E}\left(\|R_\Lambda(s)\|\right),
\end{align*}
and hence that $\mathbb{E}(\|AX(t)-b\|) = \mathcal{O}\left(\frac{1}{t^2}\right)$ as $t \to +\infty$. 

Now, we examine, for every $t \geq t_0$,
    \begin{align*}
   0 \leq  \mathcal{L}(X(t),\lambda_*) - \mathcal{L}(x_*,\Lambda(t)) & = \mathcal{L}(X(t),\lambda_*) -  f_* = f(X(t)) - f_* + \langle \lambda_*, AX(t)-b\rangle\\
& \leq \mathcal{L}_\beta (X(t),\lambda_*) - \mathcal{L}_\beta(x_*,\Lambda(t)),
    \end{align*}
consequently
$$|f(X(t))-f_*| \le \mathcal{L}_\beta (X(t),\lambda_*) - \mathcal{L}_\beta(x_*,\Lambda(t))+\|\lambda_*\|\|AX(t)-b\|.$$
The $\mathcal{O}\left(\frac{1}{t^2}\right)$ convergence rates established for the augmented Lagrangian gap and the feasibility residual immediately imply that $|f(X(t))-f_*| = \mathcal{O}\left(\frac{1}{t^2}\right) \ \mbox{almost surely as} \ t\rightarrow +\infty$.  Similarly, taking expectations in the preceding inequality and invoking the corresponding convergence rates in expectation, we obtain $\mathbb{E}(|f(X(t))-f_*| ) = \mathcal{O}\left(\frac{1}{t^2}\right)$ as $t\rightarrow +\infty$.

It remains to establish the convergence rate for the dual residual, to which we now turn. To this end, we define, for every $t \geq t_0$,
\begin{align*}
    P_X(t,x,y):= (\alpha-1)(x-x_*) + ty,
\end{align*}
and consider
\begin{align*}
    dP_X(t,X(t),Y(t)) & = (\alpha-1) dX(t) + Y(t)dt + tdY(t) = \alpha Y(t)dt + tdY(t)
    \\&= -t \big (\nabla f(X(t))  + A^*(\Lambda(t) + \theta t \Upsilon(t)) +\beta A^*(AX(t)-b)\big)dt + t\sigma_X(t)dW_X(t)
    \\&= -t(\nabla f(X(t)) + A^*\lambda_* + \beta A^*(AX(t)-b))dt
    \\&\qquad- tA^*(\Lambda(t)-\lambda_*)dt - \theta t^2A^*\Upsilon(t)dt + t\sigma_X(t)dW_X(t)
    \\&= -t\nabla_x \mathcal{L}_\beta(X(t),\lambda_*)dt - tA^*(\Lambda(t)-\lambda_*)dt - \theta t^2 d(A^*(\Lambda(t)-\lambda_*)) + t\sigma_X(t)dW_X(t)
    \\&= -t\nabla_x\mathcal{L}_\beta(X(t),\lambda_*)dt - \theta d(t^2A^*(\Lambda(t)-\lambda_*)) - (1-2\theta) tA^*(\Lambda(t)-\lambda_*)dt + t\sigma_X(t)dW_X(t).
\end{align*}
Therefore, for every $t \geq t_0$,
\begin{align*}
    & \ \theta t^2 A^*(\Lambda(t)-\lambda_*) + (1-2\theta)\int_{t_0}^{t} sA^*(\Lambda(s)-\lambda_*)ds
    \\= & \ P_X(t_0,X(t_0),Y(t_0))-P_X(t,X(t),Y(t)) + \theta t_0^2 A^*(\Lambda(t_0) - \lambda_*) - \int_{t_0}^{t} s\nabla_x\mathcal{L}_\beta(X(s),\lambda_*)ds + \int_{t_0}^{t} s\sigma_X(s)dW_X(s)
    \\=: & \ R_X(t).
\end{align*}
Setting
\begin{align*}
    q_\Lambda(t) := \int_{t_0}^{t}sA^*(\Lambda(s)-\lambda_*)ds
\end{align*}
and arguing exactly as for $q_X$ yields, for every $t \geq t_0$,
\begin{align*}
    A^*(\Lambda(t)-\lambda_*) = \frac{R_X(t)}{\theta t^2} - \frac{\gamma}{\theta t^{\gamma+2}} \int_{t_0}^{t} s^{\gamma-1}R_X(s)ds.
\end{align*}

We easily see that $(P_X(t,X(t),Y(t)))_{t \geq t_0}$ is bounded almost surely and in expectation.  Since
\begin{align}\label{eq:expectation-of-diffusion-integral-bounded-sigmaX}
\begin{split}
       & \ \sup_{t \geq t_0} \mathbb{E}\left(\left\|\int_{t_0}^{t} s\sigma_X(s)dW_X(s)\right\|\right) \leq \sup_{t \geq t_0} \left(\mathbb{E}\left(\left\|\int_{t_0}^{t}s\sigma_X(s)dW_X(s) \right\|^2 \right)\right)^\frac{1}{2} \\ 
= & \ \sup_{t \geq t_0} \left(\int_{t_0}^{t} s^2\|\sigma_X(s)\|_{HS}^2ds \right)^\frac{1}{2} \leq \left(\int_{t_0}^{+\infty} s^2\|\sigma_X(s)\|_{HS}^2ds\right)^\frac{1}{2} < +\infty,
\end{split}
\end{align}
the map $t \mapsto \int_{t_0}^{t} s\sigma_X(s) dW_X(s)$ is bounded in expectation and,  by invoking Theorem \ref{thm:doob}, also almost surely.

Hence, it only remains to analyze the long-term behaviour of $t \mapsto \int_{t_0}^{t} s \nabla_x \mathcal{L}_\beta (X(s),\lambda_*)ds$.  To this end, set
\begin{align*}
    \phi(x) := \mathcal{L}_\beta(x,\lambda_*)-f_* = f(x) -f_*+ \langle \lambda, Ax-b\rangle + \frac{\beta}{2}\|Ax-b\|^2.
\end{align*}
and observe that $\phi(x) \geq 0$ for every $x\in\mathcal{X}$. Furthermore, $\phi$ is convex and differentiable with Lipschitz continuous gradient whose Lipschitz constant is given by
\begin{align*}
    L_{\nabla \phi}  = L_{\nabla f} + \beta \|A\|^2 >0.
\end{align*}
We can employ the descent lemma to obtain,   for every $x\in\mathcal{X}$,
\begin{align*}
    0\leq \phi\left(x-\frac{1}{L_{\nabla \phi}}\nabla\phi(x)\right)\leq \phi(x) - \frac{1}{2L_{\nabla \phi}}\|\nabla \phi(x)\|^2,
\end{align*}
and thus
\begin{align*}
    \|\nabla \phi(x)\|^2 \leq 2L_{\nabla \phi}\phi(x),
\end{align*}
so
\begin{align}\label{eq:estimate-derivative-augmented-lagrangian}
    \|\nabla_x\mathcal{L}_\beta(X(t),\lambda_*)\|^2\leq 2L_{\nabla\phi}\phi(X(t)) = \mathcal{O}\left(\frac{1}{t^2}\right) \ \mbox{a.s.  as} \ t \to +\infty,
\end{align}
which means
\begin{align*}
    \|\nabla_x\mathcal{L}_\beta(X(t),\lambda_*)\| = \mathcal{O}\left(\frac{1}{t}\right) \ \mbox{a.s.  as} \ t \to +\infty
\end{align*}
Therefore,
\begin{align*}
    \left\|\int_{t_0}^{t} s\nabla_x\mathcal{L}_\beta(X(s),\lambda_*))ds\right\| = \mathcal{O}(t) \ \mbox{a.s.  as} \ t \to +\infty.
\end{align*}
Since the other summands of $R_X(t)$ are bounded,  it follows that
\begin{align*}
    R_X(t) = \mathcal{O}(t)  \ \mbox{a.s.  as} \ t \to +\infty.
\end{align*}
From here we obtain,  for every $t \geq t_0$,
\begin{align*}
    \|A^*(\Lambda(t)-\lambda_*)\| \leq \frac{\|R_X(t)\|}{\theta t^2} +  \frac{\gamma}{\theta t^{\gamma+2}}\int_{t_0}^{t} s^{\gamma-1} \|R_X(s)\|ds = \mathcal{O}\left(\frac{1}{t}\right) \ \mbox{a.s.  as} \ t \to +\infty.
\end{align*}
For the corresponding convergence rate in expectation, observe that the expected value of the augmented Lagrangian gap enjoys a convergence rate of $\mathcal{O}\left(\frac{1}{t^2}\right)$ as well, so taking the expectation in the first inequality of~\eqref{eq:estimate-derivative-augmented-lagrangian} yields
\begin{align*}
    \mathbb{E}\left(\|\nabla_x\mathcal{L}_\beta(X(t),\lambda_*)\|^2 \right)\leq 2L_{\nabla\phi} \mathbb{E}(\phi(X(t))) = \mathcal{O}\left(\frac{1}{t^2}\right) \ \mbox{as} \ t \to +\infty
\end{align*}
and,  so,
\begin{align*}
    \mathbb{E}(\|\nabla_x\mathcal{L}_\beta(X(t),\lambda_*)\|) = \mathcal{O}\left(\frac{1}{t}\right) \ \mbox{as} \ t \to +\infty.
\end{align*}
Since
$$\mathbb E\left\|
\int_{t_0}^{t}
s\nabla_x\mathcal L_\beta(X(s),\lambda_*)\,ds
\right\| \leq  \int_{t_0}^{t}s \mathbb E\|\nabla_x\mathcal L_\beta(X(s),\lambda_*)\|\,ds =O(t) \ \mbox{as} \ t \to +\infty,$$
we obtain
\begin{align*}
    \mathbb{E}(R_X(t)) = \mathcal{O}(t) \ \mbox{as} \ t \to +\infty,
\end{align*}
and thus
\begin{align*}
    \mathbb{E}(\|A^*(\Lambda(t)-\lambda_*)\|) = \mathcal{O}\left(\frac{1}{t}\right) \ \mbox{as} \ t \to +\infty.
\end{align*}
This finishes the proof.
\end{proof}

\section{Weak convergence of the trajectory}\label{sec3}

In this section, we establish the convergence of the trajectory generated by ~\eqref{eq:system-without-lagrangian} to a primal-dual solution of~\eqref{eq:system-without-lagrangian}.

\begin{thm}
 Let $(X,\Lambda,Y,\Upsilon)\in S_{\mathcal{X}\times\mathcal{Y}\times\mathcal{X}\times\mathcal{Y}}^\nu$, $\nu\geq 2$, be a strong solution of~\eqref{eq:system-without-lagrangian}.  Assume that $t\mapsto t\|\sigma_X(t)\|_{HS}$ and $t\mapsto t\|\sigma_\Lambda(t)\|_{HS}$ are square-integrable.  Then the primal-dual trajectory $(X(t),\Lambda(t))$ converges weakly, almost surely, to a possibly random primal-dual optimal solution of~\eqref{eq:constrained-optimization-problem}. 
\end{thm}
\begin{proof}
The convergence results we obtained previously yield, for every $(x_*, \lambda_*) \in \mathbb{S}$,  a full-measure set $\Omega_{(x_*,\lambda_*)}$ such that, for every $\omega \in\Omega_{(x_*,\lambda_*)}$,  
    \begin{align*}
        \exists \lim_{t\rightarrow +\infty} \mathcal{E}_{(x_*,\lambda_*)}(t,X(\omega,t),\Lambda(\omega,t),Y(\omega,t),\Upsilon(\omega,t)) < +\infty.
    \end{align*}
and
    \begin{align*}
        \mathcal{L}_\beta(X(\omega,t),\lambda_*)-\mathcal{L}_\beta(x_*,\Lambda(\omega,t)) & = \mathcal{O}\left(\frac{1}{t^2}\right) \ \mbox{as} \ t \to +\infty,
       \\
\sup_{t\geq t_0} \|(X(\omega,t),\Lambda(\omega,t))\|< +\infty,  \quad \|(Y(\omega,t),\Upsilon(\omega,t))\| & = \mathcal{O}\left(\frac{1}{t}\right) \ \mbox{as} \ t \to +\infty,\\
 \|AX(\omega,t) - b\| = \mathcal{O}\left(\frac{1}{t^2}\right) \ \mbox{as} \ t \to +\infty, \quad  \|A^*(\Lambda(\omega,t)-\lambda_*)\| & = \mathcal{O}\left(\frac{1}{t}\right) \ \mbox{as} \ t \to +\infty.
    \end{align*}
 However, for the following proof, we need a set $\Omega_\text{converge}$ independent of $(x_*,\lambda_*)$ to take the place of the set $\Omega_{(x_*,\lambda_*)}$ since the proof will rely on taking two weak cluster points of $(X(t),\Lambda(t))$ and then showing that they must be identical. To this end, we apply the separability of the Hilbert spaces $\mathcal{X}$ and $\mathcal{Y}$ to obtain a countable set
    \begin{align*}
        D = \{(x_k,\lambda_k): k\geq 1\} \subseteq \mathbb{S} \quad \mbox{such that} \quad   \overline{D} = \mathbb{S}.
    \end{align*}
For every $k\geq 1$, there exists a set $\Omega_{(x_k,\lambda_k)}$ of full measure such that,  for every $\omega \in \Omega_{(x_k,\lambda_k)}$, 
\begin{align*}
        \exists \lim_{t\rightarrow +\infty} \mathcal{E}_{(x_k,\lambda_k)}(t,X(\omega,t),\Lambda(\omega,t),Y(\omega,t),\Upsilon(\omega,t)) < +\infty.
    \end{align*}
and
    \begin{align*}
        \mathcal{L}_\beta(X(\omega,t),\lambda_k)-\mathcal{L}_\beta(x_k,\Lambda(\omega,t)) & = \mathcal{O}\left(\frac{1}{t^2}\right) \ \mbox{as} \ t \to +\infty,
       \\
\sup_{t\geq t_0} \|(X(\omega,t),\Lambda(\omega,t))\|< +\infty,  \quad \|(Y(\omega,t),\Upsilon(\omega,t))\| & = \mathcal{O}\left(\frac{1}{t}\right) \ \mbox{as} \ t \to +\infty,\\
  \|A^*(\Lambda(\omega,t)-\lambda_k)\| & = \mathcal{O}\left(\frac{1}{t}\right) \ \mbox{as} \ t \to +\infty.
    \end{align*}
Define
    \begin{align*}
        \Omega_\text{converge} := \bigcap_{k\geq 1} \Omega_{(x_k,\lambda_k)},  \quad \mbox{which satisfies} \quad \mathbb{P}(\Omega_*) = 1.
    \end{align*}

Fix $\omega\in \Omega_\text{converge}$ and $(x_*, \lambda_*) \in \mathbb{S}$.  Then there exists a sequence $(x_k,\lambda_k)_{k \geq 1} \subseteq D$ such that $(x_k,\lambda_k) \rightarrow (x_*,\lambda_*)$ as $k \to +\infty$. 

Let $\varepsilon >0$.  For every $t\geq t_0$, it holds
    \begin{align*}
        & \ \mathcal{E}_{(x_k,\lambda_k)}(t,X(\omega,t),\Lambda(\omega,t),Y(\omega,t),\Upsilon(\omega,t)) - \mathcal{E}_{(x_*,\lambda_*)}(t,X(\omega,t),\Lambda(\omega,t),Y(\omega,t),\Upsilon(\omega,t))
        \\ = & \ \theta^2 t^2\langle \lambda_k - \lambda_*, AX(\omega,t)-b\rangle
        \\& \ + \frac{1}{2}\big (\|X(\omega,t)-x_k+\theta t Y(\omega,t)\|^2 - \|X(\omega,t)-x_* + \theta tY(\omega,t)\|^2
        \\& \qquad \quad + \|\Lambda(\omega,t)-\lambda_k + \theta t \Upsilon(\omega,t)\|^2 - \|\Lambda(\omega,t)-\lambda_*+\theta t \Upsilon(\omega,t)\|^2 \big)
        \\& \ + \frac{\xi}{2}\big (\|X(\omega,t)-x_k\|^2-\|X(\omega,t)-x_*\|^2+\|\Lambda(\omega,t)-\lambda_k\|^2-\|\Lambda(\omega,t)-\lambda_*\|^2\big)
        \\ = & \ \theta^2t^2\langle A^*\lambda_k - A^*\lambda_*, X(\omega,t)-x_*\rangle
        \\& \ +\frac{1}{2}\big(\|X(\omega,t)-x_k\|^2 - \|X(\omega,t)-x_*\|^2 + \|\Lambda(\omega,t)-\lambda_k\|^2 - \|\Lambda(\omega,t)-\lambda_*\|^2\big)
        \\& \ + \theta t (\langle X(\omega,t)-x_k,Y(\omega,t)\rangle - \langle X(\omega,t)-x_*,Y(\omega,t)\rangle + \langle \Lambda(\omega,t)-\lambda_k,\Upsilon(\omega,t)\rangle - \langle \Lambda(\omega,t)-\lambda_*,\Upsilon(\omega,t)\rangle)
        \\& \ + \frac{\xi}{2}\big(\|X(\omega,t)-x_k\|^2-\|X(\omega,t)-x_*\|^2 + \|\Lambda(\omega,t)-\lambda_k\|^2 - \|\Lambda(\omega,t)-\lambda_*\|^2\big)
        \\ = & \ \frac{\theta(\alpha-1)}{2}\big(2\langle x_*-x_k,X(\omega,t)\rangle + \|x_k\|^2 - \|x_*\|^2 + 2\langle \lambda_*-\lambda_k,\Lambda(\omega,t)\rangle + \|\lambda_k\|^2 - \|\lambda_*\|^2\big)
        \\& \ + \theta t\langle x_*-x_k,Y(\omega,t)\rangle + \theta t \langle \lambda_*-\lambda_k,\Upsilon(\omega,t)\rangle
        \\ = & \ \langle (x_*,\lambda_*) - (x_k,\lambda_k), \theta(\alpha-1)(X(\omega,t),\Lambda(\omega,t)) + \theta t(Y(\omega,t),\Upsilon(\omega,t))\rangle
        \\ & \ + \frac{\theta(\alpha-1)}{2}(\|(x_k,\lambda_k)\|^2-\|(x_*,\lambda_*)\|^2).
    \end{align*}
  Since
    \begin{align*}
        & \ |\langle (x_*,\lambda_*) - (x_k,\lambda_k), \theta(\alpha-1)(X(\omega,t),\Lambda(\omega,t)) + \theta t(Y(\omega,t),\Upsilon(\omega,t))\rangle|
        \\
\leq & \  \|(x_*,\lambda_*)-(x_k,\lambda_k)\underbrace{\|\sup_{t\geq t_0}\|\theta(\alpha-1)(X(\omega,t),\Lambda(\omega,t)) + \theta t (Y(\omega,t),\Upsilon(\omega,t))\|}_{<+\infty} \rightarrow 0 \ \mbox{as} \ k\rightarrow +\infty
    \end{align*}
    and
    \begin{align*}
        \|(x_k,\lambda_k)\|\rightarrow \|(x_*,\lambda_*)\| \ \mbox{as} \ k\rightarrow +\infty,
    \end{align*}
    it follows that there exists $K\geq 1$ (which does not depend on $t$) such that,  for every $k\geq K$ and every $t \geq t_0$,
    \begin{align*}
        \big |\mathcal{E}_{(x_k,\lambda_k)}(t,X(\omega,t),\Lambda(\omega,t),Y(\omega,t),\Upsilon(\omega,t)) - \mathcal{E}_{(x_*,\lambda_*)}(t,X(\omega,t),\Lambda(\omega,t),Y(\omega,t),\Upsilon(\omega,t)) \big | < \frac{\varepsilon}{3}.
    \end{align*}
Since $\omega\in\Omega_K$,  
    \begin{align*}
       \exists \lim_{t\rightarrow +\infty} \mathcal{E}_{(x_K,\lambda_K)}(t,X(\omega,t),\Lambda(\omega,t),Y(\omega,t),\Upsilon(\omega,t)) < +\infty.
    \end{align*}
 Therefore,  there exists $T(K)\geq t_0$ such that, for every $s,t\geq T(K)$,  it holds
    \begin{align*}
        |\mathcal{E}_{(x_K,\lambda_K)}(t,X(\omega,t),\Lambda(\omega,t),Y(\omega,t),\Upsilon(\omega,t)) - \mathcal{E}_{(x_K,\lambda_K)}(s,X(\omega,s),\Lambda(\omega,s),Y(\omega,s),\Upsilon(\omega,s))| < \frac{\varepsilon}{3}.
    \end{align*}
From here we get that,  for every $s,t\geq T(K)$,
    \begin{align*}
        & \ |\mathcal{E}_{(x_*,\lambda_*)}(t,X(\omega,t),\Lambda(\omega,t),Y(\omega,t),\Upsilon(\omega,t)) - \mathcal{E}_{(x_*,\lambda_*)}(s,X(\omega,s),\Lambda(\omega,s),Y(\omega,s),\Upsilon(\omega,s))|
        \\
\leq & \ |\mathcal{E}_{(x_*,\lambda_*)}(t,X(\omega,t),\Lambda(\omega,t),Y(\omega,t),\Upsilon(\omega,t)) - \mathcal{E}_{(x_K,\lambda_K)}(t,X(\omega,t),\Lambda(\omega,t),Y(\omega,t),\Upsilon(\omega,t))|
        \\ & \ + |\mathcal{E}_{(x_K,\lambda_K)}(t,X(\omega,t),\Lambda(\omega,t),Y(\omega,t),\Upsilon(\omega,t)) - \mathcal{E}_{(x_K,\lambda_K)}(s,X(\omega,s),\Lambda(\omega,s),Y(\omega,s),\Upsilon(\omega,s))|
        \\& \ + |\mathcal{E}_{(x_K,\lambda_K)}(s,X(\omega,s),\Lambda(\omega,s),Y(\omega,s),\Upsilon(\omega,s)) - \mathcal{E}_{(x_*,\lambda_*)}(s,X(\omega,s),\Lambda(\omega,s),Y(\omega,s),\Upsilon(\omega,s))|
        \\ 
< & \ \varepsilon.
    \end{align*}
The Cauchy property yields
    \begin{align*}
       \exists \lim_{t\rightarrow +\infty}\mathcal{E}_{(x_*,\lambda_*)}(t,X(\omega,t),\Lambda(\omega,t),Y(\omega,t),\Upsilon(\omega,t)) < +\infty.
    \end{align*}

We can make use of the same saddle point $(x_K, \lambda_K)$ from above and the fact that $A^*\lambda_K = A^* \lambda_*$ to deduce that 
$$  \|A^*(\Lambda(\omega,t)-\lambda_*)\| = \|A^*(\Lambda(\omega,t)-\lambda_K)\| \to 0 \ \mbox{as} \ t \to +\infty.$$

In conclusion,  for every $\omega\in\Omega_\text{converge}$ and every $(x_*, \lambda_*) \in \mathbb{S}$,
\begin{align*}
        \exists \lim_{t\rightarrow +\infty} \mathcal{E}_{(x_*,\lambda_*)}(t,X(\omega,t),\Lambda(\omega,t),Y(\omega,t),\Upsilon(\omega,t)) < +\infty.
    \end{align*}
and
    \begin{align*}
        \mathcal{L}_\beta(X(\omega,t),\lambda_*)-\mathcal{L}_\beta(x_*,\Lambda(\omega,t)) & = \mathcal{O}\left(\frac{1}{t^2}\right) \ \mbox{as} \ t \to +\infty,
       \\
\sup_{t\geq t_0} \|(X(\omega,t),\Lambda(\omega,t))\|< +\infty,  \quad \|(Y(\omega,t),\Upsilon(\omega,t))\| & = \mathcal{O}\left(\frac{1}{t}\right) \ \mbox{as} \ t \to +\infty,\\
  \|AX(\omega,t) - b\| \to 0 \ \mbox{as} \ t \to +\infty, \quad \|A^*(\Lambda(\omega,t)-\lambda_*)\| & \to 0 \ \mbox{as} \ t \to +\infty.
    \end{align*}   

In what follows,  we fix $\omega\in\Omega_{\text{converge}}$ and suppress the dependence of the trajectory on $\omega$ in the notation. Given that the trajectory $(X(t),\Lambda(t))_{t \geq t_0}$ is bounded,  let $(\tilde{x},\tilde{\lambda})$ be a weak cluster point of it,  that is, there exists a sequence $(t_k)_{k\geq 1}$ with $t_k\to+\infty$ such that $(X(t_k),\Lambda(t_k))
\rightharpoonup (\tilde{x},\tilde{\lambda}) \quad\text{as }k\to+\infty$.  Furthermore, let $(x_*,\lambda_*)\in\mathbb{S}$ be a deterministic saddle point.

We have

$$AX(t_k)\to b
\quad\text{and}\quad
A^*\Lambda(t_k)\to A^*\lambda_*
\quad\text{as }k\to+\infty,$$
consequently,
$$
A\tilde{x}=b
\quad\text{and}\quad
A^*\tilde{\lambda}=A^*\lambda_*.
$$
Since
\begin{align*}
        0 \leq \mathcal{L}_\beta(\tilde{x},\lambda_*) - f_* \leq \liminf_{k\rightarrow +\infty} \mathcal{L}_\beta(X(t_k),\lambda_*)-\mathcal{L}_\beta(x_*,\Lambda(t_k)) = \lim_{t\rightarrow +\infty} \mathcal{L}_\beta(X(t),\lambda_*)-\mathcal{L}_\beta(x_*,\Lambda(t)) = 0,
    \end{align*}
$\tilde{x}$ minimizes the convex function
$\mathcal L_\beta(\cdot,\lambda_*)$, and thus
\[
\nabla f(\tilde{x})+A^*\lambda_*
+\beta A^*(A\tilde{x}-b)=0.
\]
Using the two identities established above, we obtain
\[
\nabla f(\tilde{x})+A^*\tilde{\lambda}=0
\quad\text{and}\quad
A\tilde{x}=b.
\]
It follows from the primal-dual optimality conditions that
$(\tilde{x},\tilde{\lambda})\in \mathbb{S}$.

We will close the proof by proving that the $(X(t),\Lambda(t))_{t \geq t_0}$ has a unique cluster point.  To this end, we consider two  cluster points $(x_1,\lambda_1)$ and $(x_2,\lambda_2)$.  Since they both belong to $\mathbb{S}$, it holds $A^*\lambda_1 = A^*\lambda_2$.  This means that, for every $t \geq t_0$, we have
    \begin{align*}
        & \ \mathcal{E}_{(x_1,\lambda_1)}(t,X(t),\Lambda(t),Y(t),\Upsilon(t)) - \mathcal{E}_{(x_2,\lambda_2)}(t,X(t),\Lambda(t),Y(t),\Upsilon(t))
        \\ = & \ \theta^2t^2\langle A^*(\lambda_2-\lambda_1), X(t)-x_1\rangle - \langle \theta(\alpha-1)(X(t),\Lambda(t)) + \theta t(Y(t),\Upsilon(t)), (x_1,\lambda_1)-(x_2,\lambda_2)\rangle
        \\ & \ +\frac{\theta(\alpha-1)}{2}(\|(x_1,\lambda_1)\|^2 - \|(x_2,\lambda_2)\|^2)
\\ = &  - \langle \theta(\alpha-1)(X(t),\Lambda(t)) + \theta t(Y(t),\Upsilon(t)), (x_1,\lambda_1)-(x_2,\lambda_2)\rangle +\frac{\theta(\alpha-1)}{2}(\|(x_1,\lambda_1)\|^2 - \|(x_2,\lambda_2)\|^2).
    \end{align*}
We set
    \begin{align*}
        h(x, \lambda) := \langle (x,\lambda), (x_1,\lambda_1)-(x_2,\lambda_2)\rangle,
    \end{align*}
    and, for every $t \geq t_0$,
    \begin{align*}
        H(t) := \langle \theta(\alpha-1)(X(t),\Lambda(t)) + \theta t(Y(t),\Upsilon(t)), (x_1,\lambda_1)-(x_2,\lambda_2)\rangle.
    \end{align*}
    Then, observe that, for every $t \geq t_0$,
    \begin{align}\label{eq:convergence-H-as-difference-of-energy-function-components}
        \theta t(dh(X(t),\Lambda(t))) + \theta(\alpha-1)h(X(t),\Lambda(t))dt = H(t)dt.
    \end{align}
   Since the difference of the energy functions converges to a finite limit as $t\rightarrow +\infty$,  so does $\frac{H(t)}{\theta}$.  Applying Lemma~\ref{lem:aux-convergence} pathwise to  \eqref{eq:convergence-H-as-difference-of-energy-function-components} with $r=1$ and $\lambda=\alpha-1$, we conclude that $h(X(t),\Lambda(t))$ has a finite limit as $t \to +\infty$,  which we denote by $l$. Now let $(t_k)_{k\geq 1}$ and $(s_k)_{k\geq 1}$ be chosen such that
    \begin{align*}
        &(X(t_k),\Lambda(t_k)) \rightharpoonup (x_1,\lambda_1) \ \mbox{as} \ k\rightarrow +\infty)
        \\&(X(s_k),\Lambda(s_k)) \rightharpoonup (x_2,\lambda_2) \ \mbox{as} \ k\rightarrow +\infty,
    \end{align*}
    then,
    \begin{align*}
        &\langle (x_2,\lambda_2), (x_2-x_1,\lambda_2-\lambda_1)\rangle = l = \langle (x_1,\lambda_1), (x_2-x_1,\lambda_2-\lambda_1)\rangle,
    \end{align*}
    which yields upon subtraction
    \begin{align*}
        \|(x_2 - x_1,\lambda_2-\lambda_1)\|= 0,
    \end{align*}
    thus showing that $(x_1,\lambda_1) = (x_2,\lambda_2)$.
\end{proof}

\section*{AI usage statement}
The manuscript is the authors’ original work.  AI tools, specifically GPT-6 Sol, were used primarily to identify typographical errors and to provide an additional verification of the soundness of the mathematical arguments.  All AI-generated feedback was critically reviewed by the authors,  who take full responsibility for the accuracy and integrity of the manuscript.

\renewcommand\thesection{\Alph{section}}
\renewcommand\thesubsection{\thesection.\Alph{subsection}}
\setcounter{section}{0}

\section{Appendix}
The results in this Appendix are formulated for the following general stochastic differential equation on $[t_0, +\infty]$, where $t_0 \geq 0$,
    \begin{align}
    \tag{SDEGEN}
    \label{SDE-gen}
        \begin{cases}
            dX(t)= F(t,X(t)) dt + G(t,X(t)) dW(t) 
            \\ X(t_0)=X_0 \in \mathcal{H},
        \end{cases}
    \end{align}
defined on a filtered probability space $(\Omega,\mathcal{F},\{\mathcal{F}_t\}_{t\geq t_0},\mathbb{P})$, where $W$ denotes a cylindrical Brownian motion on $\mathcal{H}$,  $F: [t_0, +\infty) \times\mathcal{H} \to \mathcal{H}$ and $G: [t_0, +\infty) \times\mathcal{H} \to {\mathcal L}_2(\mathcal{H}, \mathcal{H})$. We equip ${\mathcal L}_2(\mathcal{H}, \mathcal{H})$ with the Hilbert-Schmidt inner product and corresponding norm $\|\cdot\|_{HS}$.

First, we must define what we mean by a ``solution of the system~\eqref{SDE-gen}".

\begin{defi}\label{def:strong-solution}(\cite[Definition 3.1]{gawarecki-mandrekar})
    A stochastic process $X : \Omega \times [t_0, +\infty) \to \mathcal{H} $  is a strong solution of~\eqref{SDE-gen} if 
    \begin{enumerate}[(i)]
        \item $X$ is adapted to $\{\mathcal{F}_t\}_{t\geq t_0}$ and has almost surely continuous path;
        \item for every $t \geq t_0$ it holds
        \begin{align*}
            \int_{t_0}^t \big(\|F(s,X(s))\| + \|G(s,X(s))\|_{HS}^2\big) ds < +\infty \quad \mbox{almost surely};
        \end{align*}
        \item for every $t \geq t_0$ it holds
        \begin{align*}
            X(t) = X_0 + \int_{t_0}^t F(s,X(s)) ds + \int_{t_0}^t G(s,X(s))dW(s) \quad \mbox{almost surely}.
        \end{align*}
    \end{enumerate}
\end{defi}

Furthermore, we introduce a class of stochastic processes characterized by a key property governing the expectation of their norm raised to a given power.

 \begin{defi}\label{def21}
(i) A stochastic process $X:\Omega \times [t_0, +\infty) \rightarrow \mathcal{H}$ is called progressively measurable, if for every $T \geq t_0$ the mapping
        \begin{align*}
            &\Omega\times [t_0,T] \rightarrow \mathcal{H}, \quad (\omega,s) \mapsto X(\omega,s),
        \end{align*}
        is $\mathcal{F}_T \otimes\mathcal{B}([t_0,T])$-measurable, where $\otimes$ denotes the product $\sigma$-algebra and $\mathcal{B}$ is the Borel $\sigma$-algebra. Further, $X$ is called adapted if $X(\cdot,T)$ is $\mathcal{F}_T$-measurable for every $T\geq t_0$.
        \item For $T \geq t_0$, we define the quotient space as
        \begin{align*}
            S_\mathcal{H}^0[t_0,T]:=\left\{X:\Omega\times[t_0,T]\rightarrow\mathcal{H}: \text{$X$ is a progressively measurable continuous stochastic process}\right\}\Big/{R_T},
        \end{align*}
where $R_T$ denotes indistinguishability on $[t_0,T]$,  and set $S_\mathcal{H}^0:=\bigcap_{T\geq t_0} S_\mathcal{H}^0[t_0,T]$. 
     
(ii) For $\nu>0$ and $T \geq t_0$, we define $S_\mathcal{H}^\nu [t_0,T]$ as the following subset of stochastic processes in $S_\mathcal{H}^0 [t_0,T]$
        \begin{align*}
            S_\mathcal{H}^\nu [t_0,T] := \left\{X\in S_\mathcal{H}^0 [t_0,T]: \quad \mathbb{E}\left(\sup_{t\in[t_0,T]} \|X(t)\|^\nu\right) < +\infty \right\}.
        \end{align*}
        Finally, we set $S_\mathcal{H}^\nu := \bigcap_{T\geq t_0} S_\mathcal{H}^\nu[t_0,T]$.
\end{defi}

\begin{prop}\label{prop:ito-formula}\cite[Theorem 2.10]{gawarecki-mandrekar}
Let $T \geq t_0$ be fixed. Let $X$ be a stochastic process given by
\begin{align*}
    X(t) = X_0 + \int_{t_0}^{t} F(s) ds + \int_{t_0}^{t} G(s) dW(s) \quad \forall t\in[t_0,T],
\end{align*}
defined, as before, on a filtered probability space $(\Omega,\mathcal{F},\{\mathcal{F}_t\}_{t_0 \leq t \leq T},\mathbb{P})$, where $X_0$ is an $\mathcal{F}_{t_0}$-measurable $\mathcal{H}$-valued random variable,  $W$ denotes a cylindrical Brownian motion on $\mathcal{H}$,  and $F:[t_0,T]\rightarrow \mathcal{H}$ and $G:[t_0,T]\rightarrow \mathcal{L}_2(\mathcal{H},\mathcal{H})$ are progressively measurable processes satisfying
\begin{align*}
    \int_{t_0}^{T} \|F(t)\| dt < +\infty \quad \mbox{and} \quad
    \int_{t_0}^{T} \|G(t)\|^2_{HS} dt < +\infty \ \mbox{a.s.}
\end{align*}
Let $\phi \in C^{1,2} ([t_0, T] \times\mathcal{H}; \R)$. Then, 
    \begin{align*}
        \Tilde{X}(t):=\phi(t,X(t))
    \end{align*}
is an It\^{o} process such that
    \begin{align*}
        d\Tilde{X}(t) = \partial_t \phi(t,X(t)) dt &+ \left\langle \nabla_x \phi(t,X(t)), F(t)\right\rangle dt + \langle \nabla_x\phi(t,X(t)),G(t) dW(t)\rangle
        \\&+ \frac{1}{2} \trace \left(\nabla_{xx}^2\phi(t,X(t)) G(t)G(t)^*\right) dt \quad \forall t \geq t_0.
    \end{align*}
    Here, $G(t)^*$ denotes the adjoint operator of $G(t)$ and $\trace(\cdot)$ the trace of a trace-class operator $A \in {\cal L}(\mathcal{H}, \mathcal{H})$, defined by
    \begin{align*}
        \trace(A) = \sum_{k=1}^\infty \langle Ae_k, e_k\rangle,
    \end{align*}
    where $\{e_k\}_{k\in\N}$ denotes an orthonormal basis of the Hilbert space $\mathcal{H}$.
    Further, if, for every $t_0 \leq t \leq T$,
    \begin{align*}
        \mathbb{E}\left(\int_{t_0}^t \|G(s)^*\nabla_x\phi(s,X(s))\|^2 ds\right)<+\infty,
    \end{align*}
    then $t \mapsto \int_{t_0}^t\left\langle G(s)^*\nabla_x\phi(s,X(s)), dW(s) \right\rangle$ is, for every $t_0 \leq t \leq T$, a square integrable continuous martingale with expected value $0$.
\end{prop}

In the proof of the existence and uniqueness theorem of solutions for~\eqref{eq:system-without-lagrangian}, the following result is crucial.
\begin{thm}\label{thm:existence-uniqueness-solutions}
Consider the general stochastic differential equation \eqref{SDE-gen} and let $T \geq t_0$. Assume that  $F$ and $G$ are jointly measurable, i.e. $F:[t_0,T]\times \mathcal{H}\rightarrow \mathcal{H}$ and $G:[t_0,T]\times \mathcal{H}\rightarrow \mathcal{L}_2(\mathcal{H},\mathcal{H})$ are  $\mathcal{B}([t_0,T])\otimes\mathcal{B}(\mathcal{H})$-measurable, and also measurable with respect to the product $\sigma$-field $\mathcal{B}([t_0,t])\otimes \mathcal{B}(\mathcal{H})$ on $[t_0,t]\times\mathcal{H}$ for every $t_0\leq t\leq T$.

\begin{enumerate}[(i)]
\item\label{thm:item:existence-uniqueness-strong-solution} (\cite[Theorem 3.3]{gawarecki-mandrekar}) Assume that the following conditions hold:
   \begin{enumerate}[(1)]
       \item There exists a constant $\ell$ such that for every $X \in C([t_0,T],\mathcal{H})$ almost surely it holds
       \begin{align*}
           \|F(t,X(\omega,t))\| + \|G(t,X(\omega,t))\|_{HS} \leq \ell \left(1+\sup_{t_0\leq s\leq T} \|X(\omega, s)\| \right) \ \mbox{for every} \ t_0 \leq t \leq T \ \mbox{and} \ \omega\in\Omega.
       \end{align*}
       \item There exists $K > 0$ such that for every $X,Y \in C([t_0,T],\mathcal{H}), t_0 \leq t \leq T$ and $\omega\in\Omega$,
       \begin{align*}
           \|F(t,X(\omega,t)) - F(t,Y(\omega,t))\| + \|G(t,X(\omega,t))-G(t,Y(\omega,t))\|_{HS} \leq K\sup_{t_0\leq s\leq T} \|X(\omega, s) - Y(\omega, s)\|.
       \end{align*}
   \end{enumerate}
Then, ~\eqref{SDE-gen} has a unique strong solution on $[t_0,T]$.
   \item(\cite[Theorem A.7]{soto-fadili-attouch}, \cite[Theorem 5.2.1]{oksendal})\label{thm:item:help-existence-uniqueness} Additionally, assume that there exists $C>0$ such that
   \begin{align*}
       \|F(t,x)-F(t,y)\| + \|G(t,x)-G(t,y)\|_{HS} \leq C \|x-y\| \quad \mbox{for every} \ x,y\in\mathcal{H} \ \mbox{and} \ t_0 \leq t \leq T.
   \end{align*}
Then, the unique solution of the stochastic differential equation~\eqref{SDE-gen} on $[t_0, T]$ lies in $S_{\mathcal{H}}^{\nu}[t_0,T]$ for every $\nu\geq 2$.
\end{enumerate}
\end{thm}

The following theorem is central to the asymptotic analysis.

\begin{thm}(\cite[Theorem 3.9]{mao})\label{thm:A.9-in-paper}
    Let $A: [t_0, +\infty) \to \mathbb{R}$ and $U : [t_0, +\infty) \to \mathbb{R}$ be two continuous adapted increasing processes with $A(t_0)=U(t_0)=0$ almost surely. Let $N: [t_0, +\infty) \to \mathbb{R}$ be a real-valued continuous local martingale with $N(t_0)=0$ almost surely and $\xi$ be a nonnegative $\mathcal{F}_{t_0}$-measurable random variable. Define
    \begin{align*}
        X(t):=\xi + A(t) - U(t) + N(t) \quad \forall t\geq t_0.
    \end{align*}
    If $X(\cdot)$ is nonnegative and $\lim_{t\rightarrow +\infty}{A(t)} < +\infty$ almost surely, then the limits $\lim_{t\rightarrow +\infty}{X(t)} <+\infty$ and $\lim_{t\rightarrow +\infty}{U(t)} < +\infty$ exist almost surely.
\end{thm}

The following lemma whose deterministic version was proved in~\cite{bot-hulett-nguyen} is a key element in the asymptotic analysis. For a proof of the stochastic version, see~\cite{bot-s-heavy-ball}.

\begin{lem}\label{lem:aux-convergence}
    Let $\lambda >0, r\in[0,1], t_0 \geq 0$ and $\phi:[t_0,+\infty) \rightarrow \R$ an It\^{o} process with $\phi(t) = \phi(t_0) + \int_{t_0}^{t} \psi(s) ds$ almost surely such that $\lim_{t\rightarrow +\infty} (\lambda\phi(t) + t^r\psi(t)) = \ell \in \R$ almost surely. Then, $\lim_{t\rightarrow +\infty} \phi(t) = \frac{\ell}{\lambda}\in\R$ almost surely.
\end{lem}

The following Hilbert-space-valued version of Doob's martingale convergence theorem will be employed in the asymptotic analysis.

\begin{thm}[{\cite[Theorem 38]{mfa-tikh}}]\label{thm:doob}
Let $\mathcal H$ be a separable real Hilbert space and $M: [t_0, +\infty) \to {\mathcal H}$ be a continuous
martingale satisfying
\[
\sup_{t\geq t_0}\mathbb E(\|M(t)\|^2)<+\infty.
\]
Then there exists an $\mathcal H$-valued random variable
$M(\infty) \in L^2(\Omega;\mathcal H)$ such that
\[
\lim_{t\to+\infty}\|M(t)-M(\infty)\|=0
\quad \text{a.s.}
\]
\end{thm}

\printbibliography
\end{document}